\documentclass[a4paper,12pt]{article}
\usepackage{hyperref}
\usepackage[english]{babel}
\usepackage[T1]{fontenc}
\usepackage[utf8]{inputenc}
\usepackage{amsfonts}
\usepackage{amssymb}
\usepackage{amsmath}
\usepackage{graphicx}
\usepackage{cite}
\usepackage{epsfig}
\usepackage{psfrag}
\usepackage{tikz}
\usetikzlibrary{matrix,arrows,decorations.pathmorphing,positioning} 
\usetikzlibrary{decorations.markings, arrows.meta}
\usepackage{url}
\usepackage{amsthm}
\usepackage{enumerate}
\usepackage{tikz-cd}

\newtheorem{definition}{Definition}[section]

\newtheorem{remark}{Remark}[section]

\date{}

\title{\bf Deck Groupoids of Link Complements}

\author{Xerxes D. Arsiwalla$^{1, }$\footnote{\url{x.d.arsiwalla@gmail.com}}   {}  {}  {}  {}   Louis H. Kauffman$^{2, }$\footnote{\url{loukau@gmail.com}}    \\     
{ }  \\ 
{\it \small $^{1}$Wolfram Institute for Computational Foundations of Science,  USA}   \\
{\it \small $^{2}$University of Illinois at Chicago, USA} 
}

\begin{document}   
\maketitle

\begin{abstract}
Deck groupoids were recently constructed synthetically (in the context of multivariate Alexander quandles) as disjoint unions of delooping groupoids of Deck subgroups corresponding to individual link components.  Here, we provide the topological origin of these groupoids, showing how they arise naturally from the fundamental groupoid $\Pi(L)$, rather than the fundamental group, of the link complement of $S^3$. Along the way, we also identify vertex and peripheral subgroupoids of $\Pi(L)$, which encapsulate rich  peripheral and meridional data of the link complement. Finally, we show that the $i$-th vertex group of the Deck groupoid can be interpreted as the Deck group of the $i$-th coordinate-wise cyclic cover. 

\end{abstract}

\vspace{2pc}
  
\clearpage

\tableofcontents

\section{Introduction}

Alexander quandles \cite{Joyce1982, matveev1982} are algebraic systems that  encode link-coloring operations based on  abelian modules equipped with the action of a distinguished automorphism. In the setting of multivariate Alexander quandles \cite{traldi1, arsiwalla2026multivariate}, different link components are labeled by distinct invertible elements of the module. In recent work \cite{arsiwalla2026multivariate}, it was found that there is a natural formulation of these variables in terms of groupoid rings and their module theory. The starting point of that construction was a totally disconnected groupoid ${\cal G}_L(n_1,\ldots,n_m) =  \bigsqcup_{i=1}^m B\mathbb{Z}_{n_i}$ expressed as a disjoint union of delooping groupoids of Deck subgroups corresponding to individual link components. However, in    \cite{arsiwalla2026multivariate}, this groupoid was only constructed synthetically (not topologically). We will now fill that gap. The purpose of this paper is to explain how that groupoid arises naturally from the topology of an ordered, oriented link complement (of $S^3$). In particular, this realizes a \emph{Deck Groupoid}, which is derived from the data of the fundamental groupoid of the link complement, rather than the fundamental group. Though the Deck groupoid is not itself a link invariant, its role is to retain the component-wise meridional Deck groups as distinct isotropy groups. This was what enabled the construction of the multivariate Alexander quandles of \cite{arsiwalla2026multivariate} (the subsequent multivariate quandle operations arise from the groupoid ring and module theory of these Deck groupoids). For instance, a simple example of a two-object Deck  groupoid is $B\mathbb{Z}_{2} \bigsqcup B\mathbb{Z}_{3}$. The corresponding tagged-element set derived from this groupoid (namely, $\{(1, 0), (1, 1), (2, 0), (2, 1), (2, 2)\}$) forms the underlying set of the multivariate Alexander quandle whose module has a quiver presentation with two vertices  \cite{arsiwalla2026multivariate}.

Utilizing the framework of the fundamental groupoid as the natural starting point for (classical) low dimensional topology has long been proposed by R. Brown, P. Higgins, and others \cite{higgins1971categories, brown1987groups, brown2006topology, weinstein1996groupoids}; particularly, in the pursuit of a geometric foundation for homotopy theory. In our case, the fundamental groupoid, 
\[
\Pi(L) = \pi_1(X_L,\{x_1,\ldots,x_m\})
\] 
with respect to basepoints $\{x_1,\ldots,x_m\}$ (one associated with each link component), 
is connected, and contains the based link group at each object, along with all change-of-basepoint morphisms between the chosen peripheral basepoints. As we shall see,  $\Pi(L)$ indeed contains rich topological data, including subgroupoids that capture the peripheral structure.

The outline of this paper is as follows: section 2 introduces preliminary definitions of the fundamental groupoid of link complements and its properties; section 3 defines the peripheral structure in terms of groupoid data extracted from the fundamental groupoid, its abelianization maps, and homology classes; section 4 defines Deck groupoids, and their relation to coordinate-wise covering spaces; finally in section 5 we conclude with a discussion on potential implications of a groupoid formalism for link topology.

\section{Fundamental Groupoids of Link Complements}

This section consists mainly of preliminary definitions and properties of the fundamental groupoid, based on standard presentations found in \cite{brown2006topology}. 

Let $L=K_1\cup\cdots\cup K_m\subset S^3$ denote an ordered, oriented $m$-component link in $S^3$, and let
$X_L=S^3\setminus \operatorname{int}N(L)$ 
denote its complement, obtained by removing the interior of the tubular neighborhoods of the link components. Then, for each component $K_i$, $T_i=\partial N(K_i)$ denotes the boundary torus. We choose a basepoint $x_i\in T_i$ for each torus, and denote the set of these basepoints as $A=\{x_1,\ldots,x_m\}$. Throughout, we will work with the notation of paths as composed from left to right. Thus, if 
$g\colon x_i\to x_j$ and $h\colon x_j\to x_k$, then  $ gh\colon x_i\to x_k $
denotes the path obtained by first traversing $g$ and then traversing
$h$.

Following \cite{brown2006topology}, we have: 
\begin{definition} 
The fundamental groupoid of $X_L$ on the basepoint set $A$ is
\[
\Pi(L):=\pi_1(X_L,A).
\]
Its object set is $A$, and its morphisms are homotopy classes relative
to endpoints of paths in $X_L$:
\[
\Pi(L)(x_i,x_j)
=
\left\{
[\gamma]
\;\middle|\;
\gamma\colon [0,1]\to X_L,\ 
\gamma(0)=x_i,\ 
\gamma(1)=x_j
\right\}.
\]
Composition is induced by path concatenation, identity morphisms are
represented by constant paths, and inverses are represented by path
reversal.
\end{definition}

Note that, since $X_L$ is path connected, every hom-set
$\Pi(L)(x_i,x_j)$ is nonempty. Therefore, $\Pi(L)$ is a connected
groupoid. Furthermore, the vertex groups of $\Pi(L)$ are simply the automorphism groups  or isotropy groups at each basepoint $\operatorname{Aut}_{\Pi(L)}(x_i)
=
\Pi(L)(x_i,x_i)
\cong
\pi_1(X_L,x_i)$, which is isomorphic to the fundamental group of $X_L$ at that basepoint.

\begin{remark}  
\label{rem2.1}  
Every arrow $g\colon x_i\to x_j$ induces an isomorphism
\[
c_g\colon
\pi_1(X_L,x_i)
\longrightarrow
\pi_1(X_L,x_j)
 \qquad 
\mbox{defined by}  \qquad
c_g(a)=g^{-1}ag 
\]
which implies that all vertex groups of $\Pi(L)$ are isomorphic (of course, 
the induced isomorphisms depend on the chosen change-of-basepoint
arrows).  
\end{remark}

\begin{remark} 
Even though the groupoid $\Pi(L)$ depends on the chosen basepoints, as a presented
groupoid, its equivalence class does not. For instance, suppose that  
$x_i'\in T_i$ is another choice of basepoint and that
$
u_i\colon x_i\to x_i'
$ 
is represented by a path in $T_i$. Conjugation by $u_i$ defines
an equivalence between the groupoids constructed from the two
basepoint systems.
\end{remark}

Recall that for any groupoid, its vertex groups form a wide totally disconnected subgroupoid. Applying this standard construction to  $\Pi(L)$, we can define the vertex subgroupoid of $X_L$ as follows:   
\begin{definition} 
The \emph{vertex subgroupoid} of the link complement is the wide
subgroupoid
$
V(L)\subseteq \Pi(L)
$
defined by
\[
V(L)(x_i,x_i)=\pi_1(X_L,x_i),
 \qquad 
\mbox{and}  \qquad
V(L)(x_i,x_j)=\varnothing
\qquad
\text{for } i\neq j 
\]
Equivalently, one may also express it as the disjoint union
\[
V(L)=\bigsqcup_{i=1}^m B\pi_1(X_L,x_i) 
\]
where $BG$ denotes the one-object groupoid whose automorphism group
is $G$.
\end{definition}

$V(L)$ is simply the isotropy subgroupoid of $\Pi(L)$ as it consists solely of isotropy groups of $\Pi(L)$ \cite{brown2006topology}. 
Passing from $\Pi(L)$ to $V(L)$ retains every vertex
group but discards every morphism between distinct peripheral
basepoints. Therefore, the mapping $V(L)\hookrightarrow \Pi(L)$ is an inclusion or a groupoid restriction rather than a quotient of $\Pi(L)$.

\section{Peripheral Structure }

We now express the peripheral structure of the link complement $X_L$ from the perspective of the peripheral subgroupoid and its homology coordinates. This will serve as the ``many-object" version of the peripheral structure based on the fundamental groupoid. Although individual peripheral subgroups are well-known classical constructs \cite{rolfsen, crowellfox, kurlin2007peripherally}, their organization into a (wide) totally disconnected subgroupoid of the fundamental groupoid is a natural many-object reformulation we introduce here for the ensuing Deck groupoid construction.

For each component $K_i$, we choose an oriented meridian $\mu_i$ and
the preferred, zero-framed longitude $\lambda_i$, both based at
$x_i$. With the standard orientation conventions we have,
\[
\pi_1(T_i,x_i)
=
\left\langle
\mu_i,\lambda_i
\;\middle|\;
\mu_i\lambda_i=\lambda_i\mu_i
\right\rangle
\cong
\mathbb{Z}^2 
\]
Now, the inclusion  
$
\iota_i\colon T_i\hookrightarrow X_L
$ 
induces the following homomorphism
\[
(\iota_i)_*\colon
\pi_1(T_i,x_i)
\longrightarrow
\pi_1(X_L,x_i) 
\]
Using this inclusion, one can express the   classical peripheral image (for each component) of $\pi_1(T_i,x_i)$ in $\pi_1(X_L,x_i)$ as 
\[
P_i
:=
\operatorname{im}
\left(
(\iota_i)_*\colon
\pi_1(T_i,x_i)\to\pi_1(X_L,x_i)
\right)
\]

We then define:  
\begin{definition} 
The \emph{peripheral subgroupoid} of $L$ is the wide subgroupoid
$
P(L)\subseteq V(L)\subseteq\Pi(L)
$ 
defined by
\[
P(L)(x_i,x_i)=P_i, 
\qquad  
\mbox{and}  
\qquad  
P(L)(x_i,x_j)=\varnothing
\qquad
\text{for }i\neq j 
\]
Equivalently, it can also be expressed as the following disjoint union 
\[
P(L)=\bigsqcup_{i=1}^m BP_i 
\]
\end{definition}

This is the many-object counterpart of the usual peripheral system of a link. 
The groupoid $P(L)$ is a totally disconnected wide subgroupoid of
both $V(L)$ and $\Pi(L)$, thus realizing the following inclusions 
\[
P(L)\hookrightarrow V(L)\hookrightarrow\Pi(L)
\]

\begin{remark}
The standard peripheral system of a link is usually expressed using a single based-group $\pi_1(X_L,x_0)$ \cite{rolfsen, crowellfox}, within which peripheral subgroups are determined up to conjugacy (unless paths from the peripheral tori to $x_0$ are specifically chosen). The multi-basepoint fundamental groupoid \cite{brown2006topology} above  eliminates much of that artificial choice since each $P_i$ naturally lives at the object $x_i$. In this sense, $P(L)$ is the canonical groupoid packaging of classical peripheral data. 
\end{remark}

\begin{remark}
When $T_i$ is incompressible in $X_L$, then the peripheral
homomorphism $(\iota_i)_*$ is injective and
$
P_i\cong\pi_1(T_i,x_i)\cong\mathbb{Z}^2 
$. 

On the other hand, when $T_i$ is compressible, the image $P_i$ remains well-defined, but
it need not be isomorphic to the full torus group $\mathbb{Z}^2$.

However, note that for link complements in $S^3$, the   boundary tori are usually    incompressible, except for degenerate cases such as a split unknot component.  
\end{remark}

\subsection{Abelianization of Vertex Groups}

Having the peripheral subgroupoid defined above, we now construct the abelianization of its vertex groups. 

Recall that the first homology group of the link complement is freely generated by
the meridian classes 
$
H_1(X_L;\mathbb{Z})
\cong
\mathbb{Z}^m
=
\bigoplus_{j=1}^m\mathbb{Z}e_j 
$, 
where
$
[\mu_j]\longmapsto e_j 
$. For each basepoint $x_i$, let
\[
\alpha_i\colon
\pi_1(X_L,x_i)
\longrightarrow
H_1(X_L;\mathbb{Z})
\]
be the Hurewicz homomorphism, equivalently the abelianization map
followed by the canonical identification of the abelianized link group
with $H_1(X_L;\mathbb{Z})$.  
Notice that, although the domains of the maps $\alpha_i$ are different  based-fundamental groups, their common codomain is the unbased homology group  
$H_1(X_L;\mathbb{Z})$.  Hence, for each $i$, we let
$
p_i\colon
H_1(X_L;\mathbb{Z})
\longrightarrow
\mathbb{Z}
$
be the projection onto the $i$-th meridional coordinate:
\[
p_i\left(\sum_{j=1}^m a_je_j\right)=a_i 
\]
Using the above maps, one can define the classical linking number homomorphism with the component $K_i$ in the usual way (see \cite{crowellfox, rolfsen}): 
\begin{definition} 
The $i$-th \emph{meridional coordinate} is defined as the homomorphism 
\[
\varepsilon_i
:=
p_i\circ\alpha_i\colon
\pi_1(X_L,x_i)
\longrightarrow
\mathbb{Z} 
\]
In terms of linking numbers, this is the $i$-th coefficient 
of the homology class represented by $\gamma$, namely,  
$
\varepsilon_i(\gamma)
=
\operatorname{lk}(\gamma,K_i)
$   
(under the standard identification of $H_1(X_L;\mathbb{Z})$ with the
free abelian group generated by meridional  classes).
\end{definition}

\begin{remark}
For every $i$, the homomorphism $\varepsilon_i$ is surjective since  $
\varepsilon_i(\mu_i) =
p_i(e_i)
= 1
$ (the meridian $\mu_i$ represents the basis vector $e_i$ in the homology class). 
Given that the kernel 
$
\ker\varepsilon_i
=
\left\{
\gamma\in\pi_1(X_L,x_i)
\;\middle|\;
p_i\bigl(\alpha_i(\gamma)\bigr)=0
\right\} 
$, we have, upon invoking the  first isomorphism theorem (for groups),  
$
\pi_1(X_L,x_i)/\ker\varepsilon_i
\cong
\mathbb{Z}
$. 
\end{remark}

\subsection{Homology the Preferred Longitude}

Next, we need to discuss the homology of the preferred longitude $\lambda_i$. The latter  is characterized by having zero
linking number with its own component $K_i$. Its homology class may
nevertheless have nonzero coordinates corresponding to the other
components.  
For an oriented loop $\gamma\subset X_L$, the coefficient of $e_j$
in its homology class is the linking number
$
\operatorname{lk}(\gamma,K_j) 
$. Applying this to the preferred longitude $\lambda_i$, its $j$-th
coordinate is
$
\operatorname{lk}(\lambda_i,K_j)
=
\operatorname{lk}(K_i,K_j)
$ for $j\neq i$, with signs governed by the chosen conventions. Hence, under the identification
$
H_1(X_L;\mathbb{Z})
\cong
\bigoplus_{j=1}^m\mathbb{Z}e_j,
$
the preferred longitude of $K_i$ represents the class
\[
\alpha_i(\lambda_i)
=
\sum_{\substack{j=1\\j\neq i}}^m
\operatorname{lk}(K_i,K_j)e_j,
\]
up to the fixed orientation and linking  number conventions (see \cite{kurlin2007peripherally}).  
Furthermore, by the
defining zero-framing property of the preferred longitude,
$
\operatorname{lk}(\lambda_i,K_i)=0.
$. Therefore,  
\[
p_i\bigl(\alpha_i(\lambda_i)\bigr)=0,
\quad
\mbox{and hence} 
\quad
\varepsilon_i(\lambda_i)=0 
\]

Now let us consider the restriction of $\varepsilon_i$ to the peripheral image,
\[
\left.\varepsilon_i\right|_{P_i}\colon
P_i\longrightarrow\mathbb{Z} 
\]
Since $\mu_i\in P_i$ and
$
\varepsilon_i(\mu_i)=1,
$
the restriction
$
\left.\varepsilon_i\right|_{P_i}
$ 
is surjective. And, as a consequence, 
$
P_i/
\ker\left(\left.\varepsilon_i\right|_{P_i}\right)
\cong
\mathbb{Z} 
$. 

On the other hand, if the peripheral homomorphism 
$
\pi_1(T_i,x_i)\longrightarrow\pi_1(X_L,x_i)
$ 
is injective, then every
element of $P_i$ has a unique expression
$
\mu_i^a\lambda_i^b $ for  $a,b\in\mathbb{Z}
$. Given  
$
\varepsilon_i(\mu_i)=1 $ and 
$\varepsilon_i(\lambda_i)=0
$, it follows that 
$
\varepsilon_i(\mu_i^a\lambda_i^b)=a
$. 
Hence, an element lies in the kernel precisely when $a=0$. Therefore, 
$
\ker\left(\left.\varepsilon_i\right|_{P_i}\right)
=
\langle\lambda_i\rangle 
$, and 
$
P_i/\langle\lambda_i\rangle
\cong
\mathbb{Z} 
$, 
generated by the image of $\mu_i$.

In fact, the peripheral coordinate maps can be lifted to functors between groupoids in the following way. 
\begin{definition}
The homomorphisms 
$
\left.\varepsilon_i\right|_{P_i}\colon
P_i\to\mathbb{Z}
$
define a functor
\[
\varepsilon_P\colon
P(L)\longrightarrow
\bigsqcup_{i=1}^m B\mathbb{Z}
\]
where objects map to objects via the identity map, and morphisms, via the homomorphisms $\left.\varepsilon_i\right|_{P_i}$. 

Similarly, the homomorphisms
$
\varepsilon_i\colon
\pi_1(X_L,x_i)\to\mathbb{Z}
$ 
define a functor
\[
\varepsilon_V\colon
V(L)\longrightarrow
\bigsqcup_{i=1}^m B\mathbb{Z} 
\] 
where objects map to objects via the identity map, and morphisms, via the homomorphisms $\varepsilon_i$. 

Moreover, the following diagram commutes  
\[ \begin{tikzcd}[column sep=small]
P(L)
    \arrow[rr, hook]
    \arrow[dr, "\varepsilon_P"']
& &
V(L)
    \arrow[dl, "\varepsilon_V"]
\\  
&
\displaystyle\bigsqcup_{i=1}^m B\mathbb{Z}
&
\end{tikzcd} \]

\end{definition}

Here, $\varepsilon_P$ is the restriction of $\varepsilon_V$. Furthermore, the functors above are \emph{full} functors due to the fact that the homomorphisms are surjective (since each $\mu_i$ goes to
$1$).

\section{Meridional Groupoids to Deck  Groupoids}

\subsection{Meridional Coordinate Groupoids}

\begin{definition} 
The \emph{meridional coordinate groupoid} of the ordered, oriented link
$L$ is the totally disconnected groupoid
\[
G_L
=
\bigsqcup_{i=1}^m B\langle t_i\rangle 
\]
where the generator $t_i$ represents one positive traversal of the
$i$-th meridional coordinate, and 
$
\langle t_i\rangle\cong\mathbb{Z} 
$.  The object set of $G_L$ is $\{1,\ldots,m\}$, and its hom-sets are
\[
G_L(i,i)=\langle t_i\rangle
\qquad 
\mbox{and}
\qquad 
G_L(i,j)=\varnothing
\qquad
\text{for }i\neq j 
\]
\end{definition}
Moreover, since $\pi_1(X_L,x_i)/  \ker\varepsilon_i 
\cong
\langle t_i\rangle$, we have $G_L
\cong
\bigsqcup_{i=1}^m
B\bigl(\pi_1(X_L,x_i)/ \ker\varepsilon_i  \bigr)$, which in fact realizes a groupoid quotient $G_L\cong V(L)/N$, where $N = \bigsqcup_{i=1}^m BN_i$ is a wide, totally disconnected normal subgroupoid of $V(L)$, and $N_i$ denotes the normal subgroup at the object $x_i$,  generated by $\ker\varepsilon_i$.

Now, let us identify the groupoid $B\mathbb{Z}$ at the $i$-th object with
$B\langle t_i\rangle$. This specializes  $\varepsilon_V$ to the following functor:
\begin{definition}
Let $F_V\colon V(L)\longrightarrow G_L$ be an identity-on-objects functor, whose morphisms at the $i$-th vertex are given by
\[
F_{V,i}(\gamma)
=
t_i^{\varepsilon_i(\gamma)}
=
t_i^{p_i(\alpha_i(\gamma))}
\]
\end{definition}

For completeness, we also express this  definition, when restricted to the peripheral subgroupoid:  
\begin{definition}
Let $F_P\colon P(L)\longrightarrow G_L$ be an identity-on-objects functor, whose morphisms at the $i$-th vertex are given by
\[
F_{P,i}
=
\left.F_{V,i}\right|_{P_i} 
\]
\end{definition}
Hence, $F_{P,i}(\mu_i)=t_i$ and $F_{P,i}(\lambda_i)=1$ at the $i$-th vertex.  
Moreover, denoting the corresponding kernel at the $i$-th vertex as $N_i^\partial =  \ker(F_{P,i})  = \langle P_i\cap\ker\varepsilon_i \rangle$, we can also write $G_L \cong \bigsqcup_{i=1}^m B(P_i/N_i^\partial)$. Thus, there are two equivalent ways to express the groupoid $G_L$.

\subsection{Coordinate-wise Cyclic Covers}

We now show that the meridional groupoid defined above is in fact related to coordinate-wise infinite cyclic covers of $X_L$, which is what gives it the interpretation of Deck groupoids. This builds upon the groupoid-based covering space theory found in \cite{higgins1971categories, brown2006topology} (see also \cite{luo2004covering}).   

First, let us recall the standard setting of covering space theory, where one has 
\[
\phi_{\mathrm{ab}}\colon
\widetilde{X}_{\mathrm{ab}}
\longrightarrow
X_L
\]
as the universal abelian cover corresponding to the kernel of the abelianization map
\[
\pi_1(X_L,x_i)
\longrightarrow
H_1(X_L;\mathbb{Z})
\] 
taken with respect to a chosen basepoint, say $x_i$ (working with another choice of basepoint simply gives an equivalent construction upto conjugation; see Remark \ref{rem2.1}). Then, the deck transformation group associated to this cover of $X_L$ is canonically isomorphic to 
\[
\operatorname{Deck}
\bigl(
\widetilde{X}_{\mathrm{ab}}/X_L
\bigr)
\cong
H_1(X_L;\mathbb{Z})
\cong
\mathbb{Z}^m
\] 
where $t_i$ as the generator of the deck transformation corresponding to the
meridian class $e_i$. Hence,  $ \langle t_i\rangle $  is the infinite cyclic subgroup of $\operatorname{Deck}
\bigl(
\widetilde{X}_{\mathrm{ab}}/X_L
\bigr)$ generated by the $i$-th meridional
transformation. 

Clearly, the vertex group $G_L(i,i)$ is \emph{not} isomorphic to the full Deck group    $\operatorname{Deck}
\bigl(
\widetilde{X}_{\mathrm{ab}}/X_L
\bigr)$ of $X_L$ with respect to the cover $\widetilde{X}_{\mathrm{ab}}$. Instead, $G_L(i,i)$ only involves the $i$-th meridional subgroup within $\mathbb{Z}^m$. Since  $G_L$ places $\langle t_i\rangle$ and $\langle t_j\rangle$ at different objects, no product such as $t_i^at_j^b$ exists inside the groupoid when $i\neq j$.

For the above reason, in our set-up here, we  will instead work with coordinate-wise cyclic covers. These are simply the regular infinite cyclic covers associated to $\ker\varepsilon_i$, and are determined by the specific  cohomology class dual to the $i$-th meridian. 
\begin{definition}
The $i$-th coordinate-wise cyclic cover is the infinite cyclic cover 
\[
\phi_i\colon
\widetilde{X}_i
\longrightarrow
X_L
\]
defined with respect to the kernel of the  linking number homomorphism  
\[
\varepsilon_i\colon
\pi_1(X_L,x_i)
\longrightarrow
\mathbb{Z}
\] 
\end{definition}
Then, the deck group corresponding to the above cover is the following quotient: 
\[
\operatorname{Deck}(\widetilde{X}_i/X_L)
\cong
\pi_1(X_L,x_i)/  \ker\varepsilon_i    
\cong
\mathbb{Z} 
\]
whose identification with $\mathbb{Z}$ is based on the map $\varepsilon_i$. The choice of positive meridian fixes the preferred generator $t_i$, the  $i$-th meridional coordinate. 

\begin{remark}
Given that the coordinate-wise maps $\phi_i$ are specified using the homomorphisms $\varepsilon_i$, which in turn involve projections to the $i$-th meridional coordinate, implies that the covering spaces $\widetilde{X}_i$ are not merely equivalent upto change-of-basepoint arrows. Rather, the coordinate-wise covers $\widetilde{X}_i$ pick up specific information from the universal cover $\widetilde{X}_{ab}$ pertaining to the $i$-th meridian. 
\end{remark}

Hence, we find that the vertex group $G_L(i,i)$ is in fact isomorphic to the Deck group of the $i$-th meridional infinite cyclic cover 
\[
G_L(i,i)
\cong
\operatorname{Deck}(\widetilde{X}_i/X_L) 
\]
and therefore, $G_L$ itself can be interpreted as a disjoint groupoid packaging of the Deck groups of the $m$ coordinate-wise cyclic covers.

With the above ingredients in place, we can now define finite meridional groupoids, corresponding to Deck transformations of finite groups (hence the name \emph{Deck groupoids}). 
\begin{definition}
Let $n_1,\ldots,n_m$ be positive integers. Consider the homomorphisms  
\[
\pi_1(X_L,x_i)
\xrightarrow{\varepsilon_i}
\mathbb{Z}
\longrightarrow
\mathbb{Z}_{n_i} 
\]
referring to each of the $i$-th vertices. Since each of these maps is surjective, its kernel defines a connected regular $n_i$-sheeted cover  
\[
\phi_{i,n_i}\colon
\widetilde{X}_{i,n_i}
\longrightarrow
X_L
\] 
with Deck group $\mathbb{Z}_{n_i}$.  

Following the definition of $G_L$, this defines the totally disconnected finite meridional groupoid (or Deck groupoid):  
\[
{\cal G}_L(n_1,\ldots,n_m) =  \bigsqcup_{i=1}^m B\mathbb{Z}_{n_i}
\]
\end{definition}
From the above definition, it follows that the vertex groups of ${\cal G}_L$ are 
\[
{\cal G}_L(n_1,\ldots,n_m)(i,i)
\cong
\operatorname{Deck}(\widetilde{X}_{i,n_i}/X_L) \cong \mathbb{Z}_{n_i} 
\]
and this groupoid is related to $G_L$ via the quotient 
\[
{\cal G}_L(n_1,\ldots,n_m) =  G_L
\Big/
\bigsqcup_{i=1}^m
B\langle t_i^{n_i}\rangle 
\]
${\cal G}_L(n_1,\ldots,n_m)$ thus encodes  finite cyclic Deck groups of link meridians, coordinate by coordinate (in contrast to the product group $\prod_{i=1}^m\mathbb{Z}_{n_i}$).

\section{Conclusions and Discussion}

In this work, we have put forth  a topological origin for the totally disconnected cyclic groupoid ${\cal G}_L(n_1,\ldots,n_m)$ that recently appeared in the multivariate Alexander quandle construction of \cite{arsiwalla2026multivariate}. This is a finite Deck groupoid, whose vertex groups consist of finite Deck groups $\mathbb{Z}_{n_i}$ corresponding to meridians associated to distinct link components. Besides finite Deck transformations, we showed that this groupoid comes from the meridional coordinate groupoid $G_L = 
\bigsqcup_{i=1}^m B\mathbb{Z}$, which in turn was shown to be a  component-wise cyclic quotient of totally disconnected subgroupoids $P(L)\hookrightarrow V(L)\hookrightarrow\Pi(L)$ of the fundamental groupoid of the link complement $\Pi(L)$. Hence, what we have demonstrated here is a natural factorization of subgroupoids of the fundamental groupoid of a link complement, from which one can extract useful peripheral structure, necessary for multivariate quandle constructions.

In terms of the maps $\varepsilon_i\colon \pi_1(X_L,x_i) \longrightarrow H_1(X_L;\mathbb{Z}) \longrightarrow \mathbb{Z}$ (composed of abelianization followed by projection on the $i$-th meridional coordinate), we have defined coordinate-wise  infinite cyclic covers, and shown that the $i$-th vertex group of $G_L$ can be interpreted as the Deck group of this coordinate-wise cyclic cover (and importantly, not the Deck group $\mathbb{Z}^m$ of the universal abelian cover). This points in the direction of a fundamental groupoid  covering space theory for link complements that builds upon constructions described in \cite{higgins1971categories, brown2006topology, luo2004covering}. 

The choice of the Deck groupoid $G_L$ versus the Deck group $\mathbb{Z}^m$ has consequences for the ring and module theory of the link complement. For instance, the groupoid ring of $G_L$ is 
$
\mathbb{Z}[G_L]
\cong
\bigoplus_{i=1}^m\mathbb{Z}[t_i,t_i^{-1}]
$, which is a direct sum of one-variable Laurent polynomial rings. It is not the
multivariable Laurent polynomial ring
$
\mathbb{Z}[t_1^{\pm1},\ldots,t_m^{\pm1}],
$, which is the group ring of the full Deck group $\mathbb{Z}^m$. The former keeps different component variables in separate vertex
summands, while the latter permits mixed monomials. It was precisely (the finite version of) $\mathbb{Z}[G_L]$, and its functorial  module theory, that led to the multivariate Alexander quandles and their quiver constructions \cite{arsiwalla2026multivariate}. 

In a philosophical sense, one may place precedence on the Deck groupoid, rather than the Deck group, where the latter is obtained from the former by collapsing the many-object description to a single-object groupoid. 

Additionally, the groupoid formulation we have discussed here suggests a natural setting for a
generalized Fox calculus. The vertex-wise maps 
$
\varepsilon_i\colon  \pi_1(X_L,x_i)\longrightarrow\mathbb{Z}
$ 
provide coefficient systems for derivatives and chain complexes indexed by link components. A rigorous treatment would need to specify
the relevant algebroid modules, the boundary maps, and the manner in which change-of-basepoint data is retained. This will be addressed in a forthcoming report.

\section*{Declaration of AI Use}
AI tools were only sparingly used during the preparation of this manuscript. The mathematical contents were conceived by the authors and the text was fully written by the authors. During the preparation of this manuscript the authors made use of MS 365 Copilot (Basic plan) for proof-checking arguments for completeness, and verifying novelty of definitions. Any suggestions made by Copilot were thoroughly reviewed and only accepted if deemed satisfactory by the authors. Additionally, the Overleaf AI tool Writefull (free version) was used to correct grammatical errors. The authors take full responsibility for the contents of this manuscript.



\bibliographystyle{eptcs}
\bibliography{hottrefs.bib}

\end{document}